\documentclass[11pt]{amsart}

\usepackage[a4paper,margin=1.15in]{geometry}
\usepackage{amsmath,amssymb,amsthm,amsrefs}
\usepackage{orcidlink,hyperref,enumerate}

\theoremstyle{plain}
\newtheorem{theorem}{Theorem}[section]
\newtheorem{proposition}[theorem]{Proposition}
\newtheorem{lemma}[theorem]{Lemma}
\newtheorem{introthm}{Theorem}

\theoremstyle{definition}
\newtheorem{definition}[theorem]{Definition}

\newcommand{\A}{\mathbb{A}}
\newcommand{\Q}{\mathbb{Q}}
\newcommand{\Z}{\mathbb{Z}}
\newcommand{\calO}{\mathcal{O}}
\newcommand{\Qbar}{\overline\Q}
\newcommand{\Fix}{\operatorname{Fix}}
\newcommand{\Per}{\operatorname{Per}}
\newcommand{\Gal}{\operatorname{Gal}}

\title[Rational periodic points of quadratic H\'enon maps]{Rational periodic points of\\ reversible quadratic H\'enon maps}
\author[D. Krumm]{David Krumm\,\orcidlink{0000-0001-9999-2166}}
\address{Texas Tech University--Costa Rica, San Jos\'e, Costa Rica}
\email{dkrumm@ttu.edu}
\urladdr{https://maths.dk}

\keywords{H\'enon maps, arithmetic dynamics, rational periodic points, Galois-invariant cycles, Chabauty--Coleman method}

\subjclass[2020]{Primary 37P35; Secondary 11G30, 37P05, 37C79}

\begin{document}

\begin{abstract}
A quadratic H\'enon map over $\Q$ is reversible, i.e., conjugate to its inverse by a polynomial involution, exactly when its Jacobian determinant is $\pm 1$. We study rational periodic points in the two resulting one-parameter families. For Jacobian $-1$, Ingram conjectured that the only possible periods of rational points are $1$, $2$, $3$, $4$, $6$, and $8$. We prove that maps in this family cannot have a Galois-invariant $5$-cycle; in particular, this rules out rational points of period $5$. For Jacobian $+1$, we show that among periods $1$ through $10$, exactly period $8$ fails to occur. In both cases the reversor gives extra structure to the curves parametrizing cycles. For Jacobian $+1$, reversibility yields a natural classification of even-length cycles into three types, and we construct curves adapted to each type. The resulting rational-point problems reduce to hyperelliptic curves of genera $2$, $3$, and $8$, which we solve using the Chabauty--Coleman method.
\end{abstract}

\maketitle

% === Introduction ===

\section{Introduction}
\label{sec:intro}

Let $f(z) = z^2 + c$ with $c \in \Q$. Flynn, Poonen, and Schaefer conjectured that if $f$ has a rational point of exact period $n$, then $n \leq 3$ (\cite{FPS97}*{Conjecture~2}). This is a sharp form of the period bound predicted by the uniform boundedness conjecture of Morton and Silverman~\cite{MortonSilverman94}. Period $4$ was ruled out by Morton~\cite{Morton98}, period $5$ by Flynn, Poonen, and Schaefer~\cite{FPS97}, and period $6$ conditionally by Stoll~\cite{Stoll08}. In each case the proof determines all the rational points of a suitable dynatomic curve or a quotient of one. This paper studies the analogous problem for quadratic H\'enon maps of the affine plane, also by analyzing the rational points of curves parametrizing cycles.

A \emph{H\'enon map} over $\Q$ is a polynomial automorphism of the affine plane of the form $(x,y) \mapsto (y,\, -\delta x+p(y))$, where $\delta \in \Q^{\times}$ and $p \in \Q[y]$ has degree $d \geq 2$; it is \emph{quadratic} if $d = 2$. Over the real and complex numbers, H\'enon maps are the building blocks of plane polynomial automorphisms with nontrivial dynamics~\cite{FriedlandMilnor}*{Theorem~2.6}. By scaling to make $p$ monic and translating to remove the linear term of $p$, every quadratic H\'enon map over $\Q$ is conjugate over $\Q$ to a map of the form
\[
  H_{\delta,t}(x,y) = (y,\, -\delta x + y^2 + t), \qquad \delta \in \Q^{\times},\ t \in \Q,
\]
where $\delta$ is the Jacobian determinant. Thus quadratic H\'enon maps form a two-parameter family, indexed by $(\delta,t)$ with $\delta \neq 0$. On the excluded line $\delta = 0$ the map degenerates to $(x,y) \mapsto (y,\, y^2 + t)$, whose second coordinate is the quadratic polynomial $z \mapsto z^2 + t$; in this sense the family $z^2 + c$ lies on the boundary of the family of quadratic H\'enon maps. 

Silverman~\cite{Silverman94} proved that a quadratic H\'enon map over a number field $K$ has only finitely many $K$-rational periodic points. In analogy with the conjecture of Morton and Silverman, it is expected that for a number field $K$ and integers $d \geq 2$ and $B \geq 1$, the number of periodic points $P$ with $[K(P):K] \leq B$ of a H\'enon map of degree $d$ over $K$ is bounded in terms of $[K:\Q]$, $d$, and $B$ alone \cite{problemlist}*{Conjecture~2}. Such a bound must grow with the degree: for each odd integer $d\ge 3$, Kim, Krieger, Postolache, and Szeto~\cite{KKPS} construct a H\'enon map of degree $d$ over $\Q$ with at least $(d-4)^2$ integral periodic points. For quadratic H\'enon maps over $\Q$, the conjecture predicts a constant $N$ such that $H_{\delta,t}$ has at most $N$ rational periodic points for every $\delta \in \Q^{\times}$ and $t \in \Q$; in particular, only finitely many periods can occur.

Inside the $(\delta,t)$-plane, the two lines $\delta = \pm 1$ are distinguished by \emph{reversibility}: $H_{\delta,t}$ is conjugate to its inverse by a polynomial involution, called a \emph{reversor}, exactly when $\delta = \pm 1$ \cites{GomezMeiss03,GomezMeiss04}. For each of these two families, let $Y_1(n)$ be the Zariski closure of the locus of points of exact period $n$, and let $Y_0(n)$ be its quotient by the action of $H_{\delta,t}$; see~\S\ref{subsec:families}. Reversibility gives extra symmetry to these curves: the reversor
acts on $Y_1(n)$ and induces an involution of $Y_0(n)$.

On the line $\delta = -1$, Ingram conjectured exactly which periods occur for the family $H_{\delta,t}$: if $t \in \Q$ and $H_{-1,t}$ has a rational point of exact period $n$, then $n \in \{1,2,3,4,6,8\}$ \cite{IngramHenon}*{Conjecture~1.5}. Ingram noted that the curve $Y_1(5)$, which has genus $14$, admits several quotients \cite{IngramHenon}*{\S7}. Our first theorem uses the symmetry of $Y_0(5)$ to rule out Galois-invariant $5$-cycles. The quotient of this curve by its involution is rational, making $Y_0(5)$ a hyperelliptic curve, and standard techniques determine its rational points.

\begin{introthm}[see Theorem~\ref{thm:A}]\label{introthm:A}
There is no $t \in \Q$ such that $H_{-1,t}$ has a cycle of length $5$ that is invariant under $\Gal(\Qbar/\Q)$. In particular, $H_{-1,t}$ has no rational point of exact period $5$.
\end{introthm}

While this paper was being completed, Shmalo~\cite{Shmalo26} posted a proof that $H_{-1,t}$ has no rational point of exact period $5$, using the same curve. A similar approach applies to period $7$, but there it leads to finding the rational points on a curve of genus $5$, which we were unable to do (\S\ref{subsec:period7}).

On the line $\delta=1$, we are not aware of any conjecture specifying which periods of rational points occur. Our computations find rational cycles of every length from $1$ to $10$ except $8$ (Proposition~\ref{prop:periodsplus}). Our second result proves that period $8$ never occurs.

\begin{introthm}[see Theorem~\ref{thm:B}]\label{introthm:B}
There is no $t \in \Q$ such that $H_{1,t}$ has a rational point of exact period $8$.
\end{introthm}

In contrast to Theorem~\ref{introthm:A}, this result cannot be extended to Galois-invariant cycles: for example, $H_{1,-67/48}$ has an $8$-cycle invariant under $\Gal(\Qbar/\Q)$, defined over $\Q(\sqrt{-15})$ (\S\ref{subsec:galois8}).

Call a cycle \emph{symmetric} if the reversor $\sigma$ maps it to itself. The reversor $\sigma_t(x,y) = (y,x)$ of $H_{1,t}$ fixes the diagonal $x = y$, and its composite with $H_{1,t}$ fixes the parabola $2y = x^2 + t$. A symmetric $8$-cycle meets exactly one of these two curves in exactly two points, while a non-symmetric cycle meets neither (Lemmas~\ref{lem:rev_action} and~\ref{lem:symmetric}; see also Endler and Gallas~\cite{EndlerGallas06}). We treat these three kinds of cycles separately:
\begin{itemize}
\item \emph{Type~I}, meeting the diagonal. Marking a point of the cycle on the diagonal gives a curve birational to the classical modular curve $X_1(16)$, whose rational points are known.
\item \emph{Type~II}, meeting the parabola. These cycles are parametrized by a hyperelliptic curve of genus~$3$.
\item \emph{Non-symmetric}. Two invariants of a cycle, its orbit sum and a cubic invariant that changes sign under the reversor, give an explicit model of the curve of such cycles; it is birational to a hyperelliptic curve of genus~$8$.
\end{itemize}
The genus-$3$ and genus-$8$ curves have Jacobians of rank $2$ over $\Q$; we find their rational points by the Chabauty--Coleman method, using the implementation of Balakrishnan and Tuitman~\cite{BalakrishnanTuitman}.

Reversibility also appears elsewhere in the dynamics of H\'enon maps. Dujardin and Favre conjectured that if an irreducible complex algebraic curve contains infinitely many periodic points of a H\'enon map $H$,
then it is the fixed curve of a reversor of some iterate of $H$ \cite{DujardinFavre17}*{Conjecture~1}. They proved the converse \cite{DujardinFavre17}*{Proposition~7.1}, and Gauthier and Zhang subsequently proved the conjecture \cite{GauthierZhang}*{Theorem~A}. In the family $H_{-1,t}$, Hsia and Kawaguchi show that every point $(a,-a)$ with $a \in\Qbar$, which lies on the fixed curve of the reversor, is periodic for infinitely many parameters $t\in \Qbar$ \cite{HsiaKawaguchi}*{Theorem~D and Example~5.2}.

% --- Paper organization ---

\subsection*{Organization}
Section~\ref{subsec:setup} recalls reversibility and the structure of symmetric cycles. Section~\ref{subsec:families} introduces, for a family of reversible automorphisms of $\A^2$, the varieties $Y_1(n)$ and $Y_0(n)$; Section~\ref{subsec:quadratic} then specializes to quadratic H\'enon maps, where these varieties are curves. Section~\ref{sec:minus} treats $\delta = -1$ and proves Theorem~\ref{introthm:A}. Section~\ref{sec:plus} treats $\delta = 1$ and proves Theorem~\ref{introthm:B}. The \textsc{Magma}~\cite{Magma} code for all computations is available in \cite{code}.

% --- AI statement ---

\subsection*{Use of AI tools}
The author used the large language models Claude (Anthropic) and ChatGPT (OpenAI) during the preparation of this paper: to suggest improvements to the exposition and formatting, to search the literature (which led to the references to Endler and Gallas and to the identification of the curve in Proposition~\ref{prop:typeI} with $X_1(16)$), to independently check explicit computations and arguments, and to draft parts of the text. All mathematical content, computations, and text were verified by the author, who takes full responsibility for the paper.

% === Reversible families ===

\section{Reversible families and curves of cycles}\label{sec:prelims}

% --- Reversibility ---

\subsection{Reversibility}\label{subsec:setup}

Throughout this subsection, $H$ is a polynomial automorphism of $\A^2$ defined over a field $k$; points are taken in $\A^2(\overline k)$. A point $P$ has \emph{exact period} $n \geq 1$ if $H^n(P) = P$ and $H^m(P) \neq P$ for $0 < m < n$; its orbit $\{P, H(P), \dots, H^{n-1}(P)\}$ is then called an \emph{$n$-cycle}. An $n$-cycle $\calO \subset \A^2(\overline k)$ of $H$ is \emph{Galois-invariant} if $\gamma(\calO) = \calO$ for every $\gamma \in \Gal(\overline k/k)$, and \emph{rational} if $\calO\subseteq\A^2(k)$.

We say that $H$ is \emph{reversible} if there exists a polynomial involution $\sigma$ of $\A^2$, defined over $k$, such that $\sigma H \sigma = H^{-1}$; such a $\sigma$ is called a \emph{reversor} of $H$. Since $\sigma^2 = \mathrm{id}$, we have $\sigma H = H^{-1}\sigma$, and by induction
\begin{equation}\label{eq:sigmaHi}
  \sigma H^i = H^{-i}\sigma \qquad \text{for all } i \in \Z.
\end{equation}

\begin{lemma}\label{lem:rev_action}
For each $n \geq 1$, $\sigma$ maps $n$-cycles of $H$ to $n$-cycles of $H$.
\end{lemma}

\begin{proof}
Let $\calO$ be the cycle of a point $P$ of exact period $n$. By
\eqref{eq:sigmaHi},
\[
  H^n(\sigma(P)) = \sigma\bigl(H^{-n}(P)\bigr) = \sigma(P),
\]
so $\sigma(P)$ is periodic, and its forward and backward orbits under $H$ coincide. Again by \eqref{eq:sigmaHi}, $\sigma(H^i(P)) = H^{-i}(\sigma(P))$ for all $i \in \Z$, so $\sigma(\calO)$ is the orbit of $\sigma(P)$. Since $\sigma$ is a bijection, this orbit has $n$ points, so $\sigma(P)$ has exact period $n$ and $\sigma(\calO)$ is an $n$-cycle.
\end{proof}

A cycle $\calO$ of $H$ is \emph{symmetric} if $\sigma(\calO) = \calO$. The following is essentially well known; see the remark following Theorem~2.5 in \cite{LambQuispel94}. We include a proof since we need the precise form of part~(b). For a map $\phi$ on $\A^2$ we write $\Fix(\phi)$ for its set of fixed points.

\begin{lemma}\label{lem:symmetric}
Let $\calO$ be a symmetric $n$-cycle of $H$.
\begin{enumerate}[\upshape(a)]
\item If $n$ is odd, then $\calO$ contains exactly one point of $\Fix(\sigma)$ and exactly one point of $\Fix(H\sigma)$.
\item If $n$ is even, then $\calO$ is disjoint from one of $\Fix(\sigma)$ and $\Fix(H\sigma)$, and meets the other in exactly two points, which have the form $P$ and $H^{n/2}(P)$.
\end{enumerate}
\end{lemma}

\begin{proof}
Fix $Q \in \calO$. Since $\sigma(\calO) = \calO$, there is $k \in \Z$ with $\sigma(Q) = H^k(Q)$. Using \eqref{eq:sigmaHi} we get, for every $i \in \Z$,
\[
  \sigma\bigl(H^i(Q)\bigr) = H^{k-i}(Q), \qquad
  H\sigma\bigl(H^i(Q)\bigr) = H^{k+1-i}(Q).
\]
The points $H^i(Q)$, $i \in \Z/n\Z$, are distinct, so $H^i(Q)$ is fixed by $\sigma$ if and only if $2i \equiv k \pmod n$, and fixed by $H\sigma$ if and only if $2i \equiv k+1 \pmod n$.

If $n$ is odd, $2$ is invertible modulo $n$, so each congruence has exactly one solution. This proves~(a).

If $n$ is even, a congruence $2i \equiv c \pmod n$ has no solution when $c$ is odd, and exactly two solutions $i_0$ and $i_0 + n/2$ when $c$ is even. Exactly one of $k$ and $k+1$ is even; hence $\calO$ is disjoint from one of $\Fix(\sigma)$ and $\Fix(H\sigma)$ and meets the other in exactly the two points $P = H^{i_0}(Q)$ and $H^{i_0 + n/2}(Q) = H^{n/2}(P)$. This proves~(b).
\end{proof}

% --- Periodic loci and their quotients ---

\subsection{Periodic loci and their quotients}\label{subsec:families}

Let $H$ be a polynomial self-map of $\A^3$, defined over $\Q$, that preserves the first coordinate; that is,
\[
  H(t,x,y) = \bigl(t,\, H_t(x,y)\bigr),
\]
where $H_t = (h_1, h_2)$ with $h_1, h_2 \in \Q[t][x,y]$. For each $t_0 \in \Qbar$, specializing $t$ to $t_0$ gives a polynomial self-map $H_{t_0}$ of $\A^2$.

Assume that $H$ is an automorphism. Then $H^{-1}$ has the same form, say
\[
  H^{-1}(t,x,y) = \bigl(t,\, J_t(x,y)\bigr).
\]
It follows that for each $t_0\in\Qbar$ the map $H_{t_0}$ is an automorphism of $\A^2$, with inverse $J_{t_0}$. Thus, we may regard $\{H_t\}$ as a one-parameter family of polynomial automorphisms of $\A^2$.

Assume that $H$ has a reversor $\sigma$ preserving $t$; that is, $\sigma$ is a polynomial involution of $\A^3$, defined over $\Q$, of the form $\sigma(t,x,y) = \bigl(t,\, \sigma_t(x,y)\bigr)$, such that $\sigma H \sigma = H^{-1}$. Specializing at $t_0 \in \Qbar$ shows that each $\sigma_{t_0}$ is an involution of $\A^2$ and a reversor of $H_{t_0}$.

\begin{definition}
For $n \geq 1$ let
\[
  \Per(n) = \{ (t,x,y) \in \A^3 : H_t^n(x,y) = (x,y) \},
\]
a closed subvariety of $\A^3$ defined over $\Q$, and let $Y_1(n)$ be the Zariski closure in $\A^3$ of the set $U_n$ of points of $\Per(n)$ having exact period $n$ under iteration of $H$. The set $U_n$ is the complement in $\Per(n)$ of the closed set $\bigcup_{d \mid n,\, d < n} \Per(d)$, so it is open in $\Per(n)$; hence $Y_1(n)$ is a union of irreducible components of $\Per(n)$, namely the union of all components containing a point of exact period $n$.
\end{definition}

\begin{lemma}\label{lem:preserve}
For every $n \geq 1$, the maps $H$ and $\sigma$ restrict to automorphisms of $\Per(n)$ and of $Y_1(n)$ over the $t$-line, defined over $\Q$. On $\Per(n)$, and hence on $Y_1(n)$, we have $H^n = \mathrm{id}$.
\end{lemma}

\begin{proof}
If $H^n(P) = P$, then $H^n(H^{\pm 1}P) = H^{\pm 1}P$. Also $H^n(\sigma P) = \sigma H^{-n}(P) = \sigma P$ by \eqref{eq:sigmaHi}. Thus $H$, $H^{-1}$, and $\sigma = \sigma^{-1}$ map $\Per(n)$ into itself. The restrictions of $H$ and $H^{-1}$ are inverse automorphisms, and $\sigma$ restricts to an involution. By definition of $\Per(n)$, $H^n$ is the identity on it.

Now let $P$ have exact period $n$. Then $H^{\pm1}(P)$ has exact period $n$; also $\sigma P$ has exact period $n$ by the argument in the proof of Lemma~\ref{lem:rev_action}. Thus $H^{\pm1}$ and $\sigma$ preserve the set $U_n$ of points of exact period~$n$. These maps are automorphisms of $\A^3$, hence homeomorphisms in the Zariski topology, so they also preserve the closure $\overline{U_n}=Y_1(n)$.
\end{proof}

\begin{definition}
By Lemma~\ref{lem:preserve}, the restriction of $H$ to $Y_1(n)$ generates a finite cyclic group of automorphisms. Hence the quotient
\[
Y_0(n):=Y_1(n)/\langle H\rangle
\]
exists as an affine variety defined over $\Q$. Let $\pi:Y_1(n) \to Y_0(n)$ be the quotient map. Since $H$ preserves the coordinate $t$, the projection $Y_1(n)\to\A^1$, $(t,x,y)\mapsto t$, is $\langle H\rangle$-invariant, and therefore factors through $\pi$. We call the induced morphism $Y_0(n)\to\A^1$ the projection
to the $t$-line.

By \eqref{eq:sigmaHi}, $\sigma$ maps $\langle H\rangle$-orbits to $\langle H\rangle$-orbits, so it induces an automorphism $\bar\sigma$ of $Y_0(n)$ satisfying $\bar\sigma \circ \pi = \pi \circ \sigma$. 
\end{definition}

We now show that, generically, points of $Y_1(n)$ correspond to pairs $(t_0,P)$ where $P$ has exact period $n$ under $H_{t_0}$, and points of $Y_0(n)$ to pairs $(t_0,\calO)$, where $\calO$ is an $n$-cycle of $H_{t_0}$. Moreover, $\bar\sigma$ acts on $Y_0(n)$ by $(t_0,\calO) \mapsto (t_0, \sigma_{t_0}(\calO))$.

\begin{lemma}\label{lem:fibers}
Let $U_n \subseteq Y_1(n)$ be the set of points of exact period $n$ under $H$. Then $U_n$ is a dense open subset of $Y_1(n)$, and $\pi(U_n)$ is a dense open subset of $Y_0(n)$. Moreover:
\begin{enumerate}[\upshape(a)]
\item A point $(t_0,P)\in\A^3$ lies in $U_n$ if and only if $P \in \A^2(\Qbar)$ has exact period $n$ under $H_{t_0}$.
\item The map $(t_0,\calO)\mapsto \{t_0\}\times\calO$ is a bijection
\[
  \bigl\{ (t_0,\calO) : t_0 \in \Qbar \text{ and } \calO \text{ is an }
  n\text{-cycle of } H_{t_0} \bigr\}
  \xrightarrow{\ \sim\ } \pi(U_n)\subseteq Y_0(n),
\]
by which we identify points of $\pi(U_n)$ with pairs $(t_0,\calO)$. Under this identification, $\bar\sigma$ acts by $(t_0,\calO) \mapsto (t_0, \sigma_{t_0}(\calO))$.
\item For $t_0\in\Q$ and an $n$-cycle $\calO$ of $H_{t_0}$, the point $(t_0,\calO)$ of $\pi(U_n)$ is rational if and only if $\calO$ is Galois-invariant.
\end{enumerate}
\end{lemma}

\begin{proof}
The set $U_n$ is open in $\Per(n)$, hence in $Y_1(n)$, and it is dense in $Y_1(n)$ by definition of $Y_1(n)$. It is stable under $H$ and $\sigma$ by the proof of Lemma~\ref{lem:preserve}; stability under $H$ gives $\pi^{-1}(\pi(U_n)) = U_n$. Since the quotient of a variety by a finite group carries the quotient topology, $\pi(U_n)$ is open in $Y_0(n)$, and it is dense because $U_n$ is.

(a) Since $H^m(t_0,P) = \bigl(t_0, H_{t_0}^m(P)\bigr)$ for all $m$, the exact period of $(t_0,P)$ under $H$ equals that of $P$ under $H_{t_0}$.

(b) The $\Qbar$-points of $Y_0(n)$ are the $\langle H\rangle$-orbits of points in $Y_1(n)(\Qbar)$, and $\pi$ sends a point to its orbit. By~(a), the points of $U_n$ are the pairs $(t_0,P)$ with $P$ of exact period $n$ under $H_{t_0}$. The orbit of such a point is $\{t_0\}\times \calO$, where $\calO$ is the $n$-cycle of $P$. Hence the map $(t_0,\calO) \mapsto \{t_0\}\times \calO$ is well defined and surjective onto $\pi(U_n)$; it is injective because $t_0$ and $\calO$ can be read off from $\{t_0\}\times \calO$. Since $\sigma(t_0,P) = \bigl(t_0, \sigma_{t_0}(P)\bigr)$ and $\bar\sigma \circ \pi = \pi \circ \sigma$, the map $\bar\sigma$ sends $\{t_0\}\times \calO$ to $\{t_0\}\times \sigma_{t_0}(\calO)$, hence under the above bijection, sends $(t_0,\calO)$ to $\bigl(t_0,\sigma_{t_0}(\calO)\bigr)$.

(c) Since $\pi$ is defined over $\Q$, every $\gamma\in\Gal(\Qbar/\Q)$ satisfies $\gamma\circ\pi=\pi\circ\gamma$, so under the bijection in~(b) it maps $(t_0,\calO)$ to $\bigl(t_0,\gamma(\calO)\bigr)$. Hence $(t_0,\calO)$ is fixed by all of $\Gal(\Qbar/\Q)$, that is, rational, if and only if $\gamma(\calO)=\calO$ for all $\gamma$.
\end{proof}

\begin{lemma}\label{lem:curves}
Let $n \geq 1$, and assume that for every $t_0 \in \Qbar$ the map $H_{t_0}^n$ has only finitely many fixed points in $\A^2(\Qbar)$. Then every irreducible component of $\Per(n)$ is a curve that dominates the $t$-line. The same holds for $Y_1(n)$ and $Y_0(n)$.
\end{lemma}

\begin{proof}
Let $Z$ be an irreducible component of $\Per(n)$. Since $\Per(n)$ is cut out in $\A^3$ by the two coordinates of $H_t^n(x,y) - (x,y)$, Krull's height theorem gives $\dim Z\ge 1$.

Let $f:\Per(n)\to\A^1$ be the projection onto the $t$-coordinate. The fiber of $f$ over $t_0$ is the set of fixed points of $H_{t_0}^n$, which is finite by assumption. Hence $f$ has finite fibers. The set $\overline{f(Z)}$ is irreducible and cannot be a single point because then $Z$ would be contained in a (finite) fiber of $f$, contradicting $\dim Z\ge 1$. Thus $\overline{f(Z)}=\A^1$, and the restriction $f|_Z:Z\to\A^1$ is dominant. Since every nonempty fiber of $f|_Z$ is finite, the fiber dimension theorem now gives $\dim Z=1$, proving the first statement of the lemma.

Since $Y_1(n)$ is a union of irreducible components of $\Per(n)$, every component of $Y_1(n)$ is a curve dominating the $t$-line. The quotient map $\pi:Y_1(n)\to Y_0(n)$ is finite and surjective, so every irreducible component of $Y_0(n)$ is the image of a component of $Y_1(n)$, and is therefore a curve; since $\pi$ is compatible with the projections to the $t$-line, this curve also dominates the $t$-line.
\end{proof}

% --- Quadratic Henon maps ---

\subsection{Curves for quadratic H\'enon maps}\label{subsec:quadratic}

We now specialize to the normal form $H_{\delta,t}$ of \S\ref{sec:intro} with $\delta = \pm 1$. Let $H$ and $\sigma$ be the self-maps of $\A^3$ given by
\[  H(t,x,y) = \bigl(t,\, y,\, -\delta x + y^2 + t\bigr), \qquad
  \sigma(t,x,y) = \bigl(t,\, \delta y,\, \delta x\bigr).
\]
The map $H$ is an automorphism of $\A^3$ with inverse $H^{-1}(t,x,y) = \bigl(t,\, \delta(x^2 + t - y),\, x\bigr)$, and $\sigma$ is an involution. Note that $H_t=H_{\delta,t}$ and $\sigma_t(x,y)=(\delta y,\delta x)$. Using $\delta^2 = 1$, one checks that $\sigma H \sigma = H^{-1}$, so $\sigma$ is a reversor of $H$. The assumptions of \S\ref{subsec:families} are thus satisfied; in particular, we may consider the varieties $Y_1(n)$ and $Y_0(n)$.

By \cite{FriedlandMilnor}*{Theorem~3.1}, for every $t_0 \in \Qbar$ and $n \geq 1$ the map $H_{t_0}^n$ has $2^n$ fixed points counted with multiplicity, and in particular finitely many. By Lemma~\ref{lem:curves}, every irreducible component of $Y_1(n)$ and $Y_0(n)$ is a curve dominating the $t$-line. We now define one additional curve to be used in the analysis of the family $\{H_{\delta,t}\}$.

For $i \in \Z$ let $x_i := x \circ H^i \in \Q[t,x,y]$, the second coordinate of $H^i$. Since the second coordinate of $H$ is $y$, we have $x_{i+1}=(x\circ H)\circ H^i=y\circ H^i$, the third coordinate of $H^i$. Hence, $H^i(t,x,y) = (t, x_i, x_{i+1})$ for all $i$. Moreover, $x_0 = x$, $x_1 = y$, and comparing third coordinates in $H^{i+1} = H \circ H^i$ yields the recurrence
\begin{equation}\label{eq:recurrence}
  x_{i+2} = -\delta x_i + x_{i+1}^2 + t \qquad (i \in \Z).
\end{equation}

Note that $\Per(n)$ is the subvariety of $\A^3$ cut out by the equations $x_n=x$ and $x_{n+1}=y$.

\begin{definition}
For $n \geq 1$, the \emph{orbit sum} is the polynomial
\[
  u := x_0+x_1+\cdots +x_{n-1}\in \mathbb{Q}[t,x,y].
\]
\end{definition}

\begin{lemma}\label{lem:orbitsum}
For every $n \geq 1$, $u \circ \sigma = \delta u$ on $\Per(n)$.
\end{lemma}

\begin{proof}
Let $P \in \Per(n)$, say $P = (t_0, a_0, a_1)$, and put $a_i := x_i(P)$ for $i \in \Z$. Since $H^n(P) = P$, we have $a_{i+n} = a_i$. Since $H^{-i}(P) = (t_0, a_{-i}, a_{1-i})$ and $\sigma(t,x,y) = (t, \delta y, \delta x)$,
\eqref{eq:sigmaHi} gives
\[
  H^i(\sigma P) = \sigma H^{-i}(P) = (t_0,\, \delta a_{1-i},\, \delta a_{-i}).
\]
The second coordinate of $H^i(\sigma P)$ is $x_i(\sigma P)$, so
\[
  u(\sigma P) = \sum_{i=0}^{n-1} x_i(\sigma P)
  = \delta \sum_{i=0}^{n-1} a_{1-i} = \delta \sum_{j=0}^{n-1} a_j = \delta\, u(P),
\]
where the third equality holds because $1-i$ runs over all residues modulo $n$ as $i$ does.
\end{proof}

\begin{definition}\label{def:orbitsum}
Let $t_0 \in \Qbar$ and let $\calO\subseteq\A^2(\Qbar)$ be an $n$-cycle of $H_{t_0}$. The \emph{orbit sum} of $\calO$ is the sum of the first coordinates of the points of $\calO$.
\end{definition}

The polynomial $u$ computes orbit sums: if $P \in \calO$, then since $H^i(t_0,P) = \bigl(t_0, H_{t_0}^i(P)\bigr)$, the value $x_i(t_0,P)$ is the first coordinate of $H_{t_0}^i(P)$, and as $i$ runs from $0$ to $n-1$ the points $H_{t_0}^i(P)$ run through $\calO$, each exactly once. Hence 
\[
  u(t_0,P) = \sum_{i=0}^{n-1}x_i(t_0,P) = \sum_{Q \in \calO} (\text{first coordinate of } Q)
\]
is the orbit sum of $\calO$.

\begin{definition}\label{def:Cnrho}
For $n\ge 1$, define a morphism
\[\rho_n \colon Y_1(n) \to \A^2, \qquad (t,x,y) \mapsto \bigl(t,\, u(t,x,y)\bigr).\]
Let $C_n$ be the Zariski closure of the image of $\rho_n$.
\end{definition}

Since $x_i \circ H = x_{i+1}$, we have $u \circ H = x_1 + \cdots + x_n$. On $\Per(n)$ we have $x_n = x \circ H^n = x_0$ since $H^n = \mathrm{id}$ there; hence $u \circ H = u$ on $\Per(n)$. The morphism $\rho_n$ therefore factors through a map $\bar\rho_n:Y_0(n)\to\A^2$.

\begin{proposition}\label{prop:Cn}
Let $n \geq 1$.
\begin{enumerate}[\upshape(a)]
\item The automorphism $\iota(t,u) = (t,\delta u)$ maps $C_n$ to itself.
\item Suppose $t_0 \in \Q$ and $\calO$ is a Galois-invariant $n$-cycle of $H_{t_0}$ with orbit sum $u_0$. Then $(t_0,u_0) \in C_n(\Q)$.
\end{enumerate}
\end{proposition}

\begin{proof}

(a) By Lemma~\ref{lem:orbitsum}, $u \circ \sigma = \delta u$ on $\Per(n)$; this gives $\rho_n \circ \sigma = \iota \circ \rho_n$ on $Y_1(n)$. Hence $\iota$ maps $\rho_n(Y_1(n))$ into itself, and therefore maps its closure $C_n$ into itself.

(b) By Lemma~\ref{lem:fibers}(a), the points $(t_0,P)$ with $P \in \calO$ lie on $Y_1(n)$, and $\rho_n$ maps each of them to $(t_0,u_0)$. The Galois action permutes the points of $\calO$, and hence their first coordinates, so it fixes the sum $u_0$. Thus $u_0 \in \Q$ and $(t_0,u_0) \in C_n(\Q)$.
\end{proof}

% === Jacobian -1 ===

\section{Jacobian \texorpdfstring{$-1$}{-1}: no Galois-invariant \texorpdfstring{$5$}{5}-cycles}\label{sec:minus}

Throughout this section $\delta = -1$, so that
\[
  H_t(x,y) = H_{-1,t}(x,y) = (y,\, x + y^2 + t), \qquad
  \sigma_t(x,y) = (-y,-x).
\]
We use the notation and results of \S\ref{subsec:quadratic}.

% --- Periods that occur for Jacobian -1 ---

\subsection{Periods of rational cycles}\label{subsec:periodsminus}

Ingram conjectured that if $t \in \Q$ and $P \in \A^2(\Q)$ has exact period $n$ under $H_t$, then $n \in \{1,2,3,4,6,8\}$, and verified this for all $t = p/q$ with $\gcd(p,q)=1$ and $\max\{|p|,|q|\} \leq 1000$ \cite{IngramHenon}*{Conjecture~1.5, Proposition~1.6}; see also \cite{problemlist}*{Conjecture~3}. Each of these six periods occurs: Table~\ref{tab:cyclesminus} gives, for each such $n$, a parameter $t$ and values $a_i$ for $0\le i<n$ such that the points $(a_i,a_{i+1})$, with indices modulo $n$, form an $n$-cycle of $H_t$.

\begin{table}[ht]
\centering
\renewcommand{\arraystretch}{1.2}
\begin{tabular}{rll}
\hline
$n$ & $\;\;\;t$ & $a_0, a_1, \dots, a_{n-1}$ \\
\hline
$1$ & $-4$       & $-2$ \\
$2$ & $-4$       & $-2,\ 2$ \\
$3$ & $-6$       & $-3,\ 3,\ 0$ \\
$4$ & $-5$       & $-3,\ 3,\ 1,\ -1$ \\
$6$ & $-\tfrac{33}{16}$   & $-\tfrac94,\ \tfrac94,\ \tfrac34,\ \tfrac34,\ -\tfrac34,\ -\tfrac34$ \\
$8$ & $-\tfrac{9}{16}$    & $-\tfrac54,\ \tfrac54,\ -\tfrac14,\ \tfrac34,\ -\tfrac14,\ \tfrac14,\ -\tfrac34,\ \tfrac14$ \\
\hline
\end{tabular}
\medskip
\caption{Rational cycles of $H_{-1,t}$.}\label{tab:cyclesminus}
\end{table}

% --- Period 5  ---

\subsection{Period \texorpdfstring{$5$}{5}}\label{subsec:period5}

We now prove that rational $5$-cycles do not occur in this family.

\begin{theorem}\label{thm:A}
There is no $t_0 \in \Q$ for which $H_{t_0}$ has a Galois-invariant cycle of length $5$. In particular, there is no $t_0 \in \Q$ such that $H_{t_0}$ has a rational point of exact period $5$.
\end{theorem}

\begin{proof}
By Proposition~\ref{prop:Cn}(b) it suffices to show that $C_5(\Q)=\emptyset$. All computations below were carried out in \textsc{Magma}; the code is available in~\cite{code}. 

The curve $\Per(5)$ is defined by the ideal $I=(x_5-x,\ x_6-y)\subseteq\Q[t,x,y]$, with $x_5,x_6$ given by
\eqref{eq:recurrence}, and $\Per(1)$ is defined by $J=(x_1-x,\ x_2-y)$. By definition, $Y_1(5)$ is the Zariski closure of $\Per(5)\setminus\Per(1)$, and is therefore defined by the saturation of $I$ with respect to $J$ (\cite{CLO}*{Chapter~4, \S4, Theorem~10(iii)}).

Let $\rho := \rho_5$ be the map $Y_1(5)\to\A^2$ of Definition~\ref{def:Cnrho} and $C := C_5$ the closure of its image. \textsc{Magma}'s \texttt{Image} function applied to $\rho$ shows that $C$ is defined by $F(t,u)=0$, where
\[
F(t,u) = u^6 + 11tu^4 + 24u^4 + 19t^2u^2 + 96tu^2 + 180u^2 + 9t^3 + 72t^2 + 180t + 360.
\]

By Proposition~\ref{prop:Cn}(a), $C$ has an automorphism given by $\iota(t,u) = (t,-u)$; this is also clear from the displayed equation, as all powers of $u$ in $F(t,u)$ are even. The image of $C$ under $(t,u) \mapsto (t,u^2)$ is a model of the quotient $C/\iota$, and is found to have genus $0$; this suggests $C$ is hyperelliptic. Using \texttt{IsHyperelliptic} we obtain the birational morphism
 \[
  \psi \colon C \to X, \qquad
  \psi(t,u) = \Bigl( \tfrac{w}{2} + 1,\ \tfrac{w(w+6)\,u}{6} \Bigr),
  \quad w := u^2 + t,
\]
where $X$ is the genus-$2$ curve
\[
  X \colon\ y^2 = x^5 + 2x^4 - x^3 + x^2 + 3x - 6.
\]

A $2$-descent shows that the Jacobian of $X$ has rank $0$ over $\Q$, so $X(\Q)$ is computable by standard techniques; the function \texttt{Chabauty0} yields
\[X(\Q) = \{\infty,\ (-2,0),\ (1,0)\}.\]
Since $\psi$ is given by polynomials, it maps $C(\Q)$ into the affine points of $X(\Q)$. But if $\psi(t,u)$ has first coordinate $-2$, resp.\ $1$, then $t=-u^2-6$, resp.\ $t=-u^2$, and substituting these into $F(t,u)$ gives the
nonzero constants $-72$, resp.\ $360$. Hence $C(\Q)=\emptyset$.
\end{proof}

% --- Period 7 Remarks ---

\subsection{Period \texorpdfstring{$7$}{7}}\label{subsec:period7}

The same approach can be attempted for period $7$. The curve $C_7$ of Definition~\ref{def:Cnrho} has genus $16$ and is invariant under $\iota(t,u) = (t,-u)$. Its image $D$ under $(t,u) \mapsto (t,u^2)$, a model of $C_7/\iota$, has genus $5$. By Proposition~\ref{prop:Cn}(b), a Galois-invariant $7$-cycle of $H_{t_0}$ with orbit sum $u_0$ gives a point $(t_0,u_0) \in C_7(\Q)$, and hence a rational point $(t_0, u_0^2)$ of $D$ with square second coordinate.

A search finds the following rational points on $D$:
\[
  (t,v) = \bigl(-\tfrac85, 0\bigr),\ \bigl(-\tfrac{43}{24}, -\tfrac{77}{24}\bigr),\
  \bigl(-\tfrac{23}{24}, -\tfrac{121}{24}\bigr),\ \bigl(\tfrac{43}{72}, -\tfrac{1987}{72}\bigr),\
  \bigl(\tfrac78, -\tfrac{63}{8}\bigr),\ \bigl(\tfrac74, -\tfrac74\bigr),\ \bigl(-\tfrac{47}{40}, -\tfrac{153}{40}\bigr).
\]

Only the first has $v$ a square. A direct computation, decomposing the set of points of exact period $7$ of $H_{-8/5}$ into Galois orbits, shows that $H_{-8/5}$ has no Galois-invariant $7$-cycle. We conclude: \emph{if the seven points listed are the only affine rational points of $D$, then there is no $t_0 \in \Q$ for which $H_{t_0}$ has a Galois-invariant $7$-cycle.}

% === Jacobian +1 ===

\section{Jacobian \texorpdfstring{$+1$}{+1}: no rational \texorpdfstring{$8$}{8}-cycles}\label{sec:plus}

Throughout this section $\delta = 1$, so that
\[
  H_t(x,y) = H_{1,t}(x,y) = (y,\, -x + y^2 + t),\qquad \sigma_t(x,y) = (y,x).
\]

% --- Periods that occur for Jacobian +1 ---

\subsection{Periods of rational cycles}\label{subsec:periodsplus}

\begin{proposition}\label{prop:periodsplus}
For each $n \in \{1,2,3,4,5,6,7,9,10\}$ there exists $t \in \Q$ such that $H_t$ has a rational cycle of length $n$.
\end{proposition}

\begin{proof}
Table~\ref{tab:cyclesplus} gives, for each such $n$, a parameter $t$ and values $a_i$ for $0\le i<n$ such that the points $(a_i,a_{i+1})$, with indices modulo $n$, form an $n$-cycle of $H_t$.
\end{proof}

\begin{table}[ht]
\centering
\renewcommand{\arraystretch}{1.2}
\begin{tabular}{rll}
\hline
$n$ & $\;\;\;t$ & $a_0, a_1, \dots, a_{n-1}$ \\
\hline
$1$  & $-3$       & $-1$ \\
$2$  & $-4$       & $-2,\ 0$ \\
$3$  & $-5$       & $-3,\ 2,\ 2$ \\
$4$  & $-4$       & $-2,\ -2,\ 2,\ 2$ \\
$5$  & $-\tfrac{89}{16}$   & $-\tfrac{11}{4},\ -\tfrac14,\ -\tfrac{11}{4},\ \tfrac94,\ \tfrac94$ \\
$6$  & $-\tfrac{33}{16}$   & $-\tfrac74,\ -\tfrac14,\ -\tfrac14,\ -\tfrac74,\ \tfrac54,\ \tfrac54$ \\
$7$  & $-\tfrac{57}{16}$   & $-\tfrac74,\ -\tfrac34,\ -\tfrac54,\ -\tfrac54,\ -\tfrac34,\ -\tfrac74,\ \tfrac14$ \\
$9$  & $-\tfrac{1}{16}$    & $-\tfrac34,\ -\tfrac14,\ \tfrac34,\ \tfrac34,\ -\tfrac14,\ -\tfrac34,\ \tfrac34,\ \tfrac54,\ \tfrac34$ \\
$10$ & $-\tfrac{17}{16}$   & $-\tfrac54,\ -\tfrac14,\ \tfrac14,\ -\tfrac34,\ -\tfrac34,\ \tfrac14,\ -\tfrac14,\ -\tfrac54,\ \tfrac34,\ \tfrac34$ \\
\hline
\end{tabular}
\medskip
\caption{Rational cycles of $H_{1,t}$.}\label{tab:cyclesplus}
\end{table}

To find the examples in the table, we searched for rational cycles of $H_t$ over a range of parameters $t$, using two observations to restrict the parameters that need to be considered. First, as in \cite{IngramHenon}*{Lemma~7.2}, comparing $\ell$-adic valuations in \eqref{eq:recurrence} for each prime $\ell$ shows that if $H_t$ has a rational periodic point, then the denominator of $t$ is a square. Second, summing
\eqref{eq:recurrence} over an $n$-cycle with points $(a_i,a_{i+1})$ gives $\sum_i (a_i - 1)^2 = n(1 - t)$, so $H_t$ has no real cycles, hence no rational ones, when $t > 1$. Accordingly, we searched all $t=A/B^2$ with $A,B\in\Z$, $1\le B\le 200$, and $-20\le t\le 1$.

% --- Rational 8-cycles ---

\subsection{Rational \texorpdfstring{$8$}{8}-cycles}\label{subsec:8plus}

The rest of this section rules out rational $8$-cycles.

\begin{theorem}\label{thm:B}
There is no $t_0\in\Q$ for which $H_{t_0}$ has a rational point of exact period $8$.
\end{theorem}

We classify cycles of even length into three kinds and treat each kind by determining the rational points on an explicit curve.

For $t_0 \in \Qbar$, the fixed locus of $\sigma_{t_0}$ is the diagonal $\Delta:=\{y=x\}\subset \A^2$, and that of $H_{t_0}\sigma_{t_0}$ is the parabola $\Pi_{t_0} := \{2y = x^2 + t_0\}\subset \A^2$. Let $\calO$ be a cycle of $H_{t_0}$ of even length $n$. If $\calO$ is symmetric, then by Lemma~\ref{lem:symmetric} it meets exactly one of $\Delta$ and $\Pi_{t_0}$, and the intersection consists of two points interchanged by $H_{t_0}^{n/2}$. If $\calO$ is non-symmetric, it meets neither $\Delta$ nor $\Pi_{t_0}$: a point $P \in \calO$ fixed by $\sigma_{t_0}$ or by $H_{t_0}\sigma_{t_0}$ satisfies $\sigma_{t_0}(P) \in \calO$, so $\sigma_{t_0}(\calO) = \calO$ by the proof of Lemma~\ref{lem:rev_action}. Thus exactly one of the following holds:
\begin{enumerate}[\upshape(i)]
\item $\calO$ meets $\Delta$; we say $\calO$ is \emph{symmetric of type~I};
\item $\calO$ meets $\Pi_{t_0}$; we say $\calO$ is \emph{symmetric of type~II};
\item $\calO$ is non-symmetric, and meets neither.
\end{enumerate}

\subsubsection*{Symmetric cycles}
The map $H_t\sigma_t$ is also a reversor of $H_t$: by \eqref{eq:sigmaHi}, $(H_t\sigma_t)^2=H_t(\sigma_tH_t)\sigma_t=H_tH_t^{-1}\sigma_t^2=\mathrm{id}$ and $(H_t\sigma_t)H_t(H_t\sigma_t)=H_t(\sigma_tH_t^2\sigma_t)=H_t^{-1}$.

\begin{lemma}\label{lem:symper}
Let $t_0\in\Qbar$, let $\varepsilon\in\{\sigma_{t_0},\,H_{t_0}\sigma_{t_0}\}$, and let $P\in\Fix(\varepsilon)$. For every $m\ge 1$, $H_{t_0}^{2m}(P)=P$ if and only if $H_{t_0}^m(P)\in\Fix(\varepsilon)$.
\end{lemma}

\begin{proof}
By \eqref{eq:sigmaHi} applied to the reversor $\varepsilon$, we have $H_{t_0}^{-m}(P)=H_{t_0}^{-m}\varepsilon(P)=\varepsilon H_{t_0}^m(P)$. Hence $H_{t_0}^{2m}(P)=P$ if and only if $H_{t_0}^m(P)=\varepsilon\bigl(H_{t_0}^m(P)\bigr)$.
\end{proof}

For $\star\in\{\mathrm I,\mathrm{II}\}$, define polynomials $g_\star,h_\star\in\Q[t,a]$ by
\begin{align*}
  g_{\mathrm I}&=(x_5-x_4)(t,a,a), &
  h_{\mathrm I}&=(x_3-x_2)(t,a,a),\\
  g_{\mathrm{II}}&=(2x_5-x_4^2-t)\bigl(t,a,\tfrac{a^2+t}{2}\bigr), &
  h_{\mathrm{II}}&=(2x_3-x_2^2-t)\bigl(t,a,\tfrac{a^2+t}{2}\bigr).
\end{align*}
Computing these polynomials, we find that $g_{\mathrm I}$ and $g_{\mathrm{II}}$ have
total degrees $16$ and $32$, and the same degrees in $a$. By Lemma~\ref{lem:symper} with $m=4$ and $m=2$, a point $(a_0,a_0)\in\Delta$ is fixed by $H_{t_0}^8$, resp.\ $H_{t_0}^4$, if and only if $g_{\mathrm I}(t_0,a_0)=0$, resp.\ $h_{\mathrm I}(t_0,a_0)=0$; likewise for points of $\Pi_{t_0}$, with $g_{\mathrm{II}}$ and $h_{\mathrm{II}}$.

\begin{lemma}\label{lem:Dstar}
For $\star\in\{\mathrm I,\mathrm{II}\}$, let $F_\star$ be the product of the distinct monic irreducible factors of $g_\star$ in $\Q[t][a]$ that do not divide $h_\star$, and let $D_\star\subset\A^2$ be the affine curve $F_\star=0$. Put $b_{\mathrm I}(t,a)=a$ and $b_{\mathrm{II}}(t,a)=\tfrac{a^2+t}{2}$.
\begin{enumerate}[\upshape(a)]
\item For $t_0,a_0\in\Qbar$, the point $P=\bigl(a_0,b_\star(t_0,a_0)\bigr)$ has exact period $8$ under $H_{t_0}$ if and only if $(t_0,a_0)\in D_\star$ and $h_\star(t_0,a_0)\neq 0$.
\item The polynomial $F_{\mathrm I}$, resp.\ $F_{\mathrm{II}}$, is absolutely irreducible, of degree $12$, resp.\ $24$, in $a$.
\item The map $\tau_\star(t,a)=\bigl(t,\,x_4(t,a,b_\star(t,a))\bigr)$ restricts to an involution of $D_\star$.
\end{enumerate}
\end{lemma}

\begin{proof}
(a) By Lemma~\ref{lem:symper}, $P$ is fixed by $H_{t_0}^8$, resp.\ $H_{t_0}^4$, if and only if $g_\star(t_0,a_0)=0$, resp.\ $h_\star(t_0,a_0)=0$. If $P$ has exact period $8$, then $g_\star(t_0,a_0)=0\neq h_\star(t_0,a_0)$; some irreducible factor $f$ of $g_\star$ vanishes at $(t_0,a_0)$, and $f\nmid h_\star$, so $f$ divides $F_\star$ and therefore $F_\star(t_0,a_0)=0$. Conversely, if $F_\star(t_0,a_0)=0\neq h_\star(t_0,a_0)$, then $g_\star(t_0,a_0)=0$ because $F_\star\mid g_\star$, so the period of $P$ divides $8$ but not $4$, and hence equals $8$.

(b) This is a computation.

(c) Let $D_\star^\circ=\{h_\star\neq0\}\cap D_\star$. Since $F_\star$ is absolutely irreducible and does not divide $h_\star$, the curves $D_\star$ and $\{h_\star=0\}$ meet in finitely many points, so $D_\star^\circ$ is dense in $D_\star$.

Let $(t_0,a_0)\in D_\star^\circ$. By~(a), the point $P=\bigl(a_0,b_\star(t_0,a_0)\bigr)$ has exact period $8$ under $H_{t_0}$, and it lies on $\Delta$, resp.\ $\Pi_{t_0}$. Hence $H_{t_0}^4(P)$ also has exact period $8$,
and by Lemma~\ref{lem:symper} with $m=4$ it lies on $\Delta$, resp.\ $\Pi_{t_0}$. Since $H^4_t(x,y)=(x_4,x_5)$, the first coordinate of $H_{t_0}^4(P)$ is $a_1:=x_4\bigl(t_0,a_0,b_\star(t_0,a_0)\bigr)$, so $\tau_\star(t_0,a_0)=(t_0,a_1)$ and $H_{t_0}^4(P)=\bigl(a_1,b_\star(t_0,a_1)\bigr)$. By~(a) applied to $(t_0,a_1)$, we conclude that $\tau_\star(t_0,a_0)\in D_\star^\circ$. Thus $\tau_\star$ maps $D_\star^\circ$ into itself.

Since $\tau_\star$ is a morphism $\A^2\to\A^2$ and $D_\star^\circ$ is dense in the closed set $D_\star$, it follows that $\tau_\star(D_\star)\subseteq D_\star$. Moreover, applying the same argument to $(t_0,a_1)$ and the point $H_{t_0}^4(P)=\bigl(a_1,b_\star(t_0,a_1)\bigr)$ gives $\tau_\star(t_0,a_1)=(t_0,a_2)$, where $a_2$ is the first coordinate of $H_{t_0}^8(P)=P$, so $a_2=a_0$. Hence $\tau_\star^2=\mathrm{id}$ on $D_\star^\circ$, and therefore on $D_\star$, because the locus where two morphisms agree is closed.
\end{proof}

\begin{proposition}\label{prop:typeI}
There is no $t_0 \in \Q$ for which $H_{t_0}$ has a rational $8$-cycle of type~I.
\end{proposition}

\begin{proof}
By Lemma~\ref{lem:Dstar}(a), a rational $8$-cycle of type~I for $t_0\in\Q$ gives a rational point of $D_{\mathrm I}$. It therefore suffices to show that $D_{\mathrm I}(\Q)=\emptyset$. The curve $D_{\mathrm I}$ has genus $2$, and \textsc{Magma} gives a birational map $\phi\colon D_{\mathrm I}\dashrightarrow X_1(16)$ to the modular curve
\[
  X_1(16)\colon y^2 = x(x^2+1)(x^2+2x-1).
\]
Since no elliptic curve over $\Q$ has a rational point of order $16$ \cite{Mazur77}, $X_1(16)(\Q)$ consists of the six rational cusps $\infty,\ (0,0),\ (1,\pm2),\ (-1,\pm2)$. Computing the rational points of $D_{\mathrm I}$ in the fiber of $\phi$ over each of these, and in the base locus of $\phi$, we find none. Hence $D_{\mathrm I}(\Q)=\emptyset$.
\end{proof}

\begin{proposition}\label{prop:typeII}
There is no $t_0 \in \Q$ for which $H_{t_0}$ has a rational $8$-cycle of type~II.
\end{proposition}

\begin{proof}
By Lemma~\ref{lem:Dstar}(a), a rational $8$-cycle of type~II for $t_0\in\Q$ gives a rational point of $D_{\mathrm{II}}$, so it suffices to show that $D_{\mathrm{II}}(\Q)=\emptyset$. The curve $D_{\mathrm{II}}$ has genus $9$.

By Lemma~\ref{lem:Dstar}(c), $\tau=\tau_{\mathrm{II}}$ is an involution of $D_{\mathrm{II}}$ given by $\tau(t,a)=(t,a')$, where $a'(t,a)=x_4\bigl(t,a,\tfrac{a^2+t}{2}\bigr)$. Since $\tau^2(t,a)=\tau\bigl(t,a'(t,a)\bigr)=\bigl(t,a'(t,a'(t,a))\bigr)$ and $\tau^2=\mathrm{id}$, we have $a'\bigl(t,a'(t,a)\bigr)=a$ on $D_{\mathrm{II}}$.  It follows that the function $a+a'$ on $D_{\mathrm{II}}$ is $\tau$-invariant, so the map $\lambda\colon D_{\mathrm{II}}\to\A^2$, $(t,a)\mapsto(t,a+a')$, factors through $D_{\mathrm{II}}/\tau$. 

\textsc{Magma}'s \texttt{Image} function gives defining equations for the closure of $\lambda(D_{\mathrm{II}})$, which we denote by $D_{\mathrm{II}}^+$. We compute that $D_{\mathrm{II}}^+$ is an absolutely irreducible curve of genus $3$, and that $\lambda\colon D_{\mathrm{II}}\to D_{\mathrm{II}}^+$ has degree $2$; thus $D_{\mathrm{II}}^+$ is a birational model of $D_{\mathrm{II}}/\tau$. Since $\lambda$ is a morphism defined over $\Q$, it maps $D_{\mathrm{II}}(\Q)$ into $D_{\mathrm{II}}^+(\Q)$. We determine all rational points on $D_{\mathrm{II}}^+$ and check that none of them lifts to $D_{\mathrm{II}}$.

\textsc{Magma}'s \texttt{IsHyperelliptic} gives a birational map $\psi\colon D_{\mathrm{II}}^+\dashrightarrow X_{\mathrm{II}}$ to the curve
\[
  X_{\mathrm{II}} \colon y^2 = x^8 - 4x^6 - 8x^5 + 64x^3 - 128x + 64.
\]
A $2$-descent shows that the Jacobian of $X_{\mathrm{II}}$ has rank at most $2$, less than the genus $3$, and the differences of the rational points listed below generate a subgroup of rank $2$. The Chabauty--Coleman method at $p = 5$, using the implementation of \cite{BalakrishnanTuitman}, then gives
\[
  X_{\mathrm{II}}(\Q) = \{\infty^{\pm},\ (0,\pm 8),\ (\pm 2,\pm 8),\ (-4,\pm 232)\}.
\]
Computing the rational points of $D_{\mathrm{II}}^+$ in the fiber of $\psi$ over each point of $X_{\mathrm{II}}(\Q)$, and in the base locus of $\psi$, we conclude that
\[
  D_{\mathrm{II}}^+(\Q) = \{\bigl(-\tfrac{25}{16},-2\bigr),\ \bigl(\tfrac{7}{16},2\bigr),\
  \bigl(-\tfrac{73}{16},4\bigr),\ \bigl(-\tfrac{889}{144},4\bigr)\}.
\]
For each of the four points listed, the fiber of the morphism $\lambda:D_{\mathrm{II}}\to D_{\mathrm{II}}^+$ over the point contains no rational point of $D_{\mathrm{II}}$. Hence $D_{\mathrm{II}}(\Q)=\emptyset$.
\end{proof}

\subsubsection*{Non-symmetric cycles}
We construct a curve parametrizing non-symmetric $8$-cycles in the family $\{H_t\}$. Recall that $U_8\subseteq\Per(8)$ denotes the set of points of exact period $8$ under $H$, and is a dense open subset of $Y_1(8)$. Let $N\subseteq U_8$ be the union of the non-symmetric $8$-cycles of $H$. For  $j\in\Z$, the map $H^j$ has coordinates $(t,x_j,x_{j+1})$; by the classification above, a point $P\in U_8$ lies in $N$ if and only if none of the polynomials $x_{j+1}-x_j$ and $2x_{j+1}-x_j^2-t$, for $0\le j\le 7$, vanishes at $P$. Thus $N$ is open in $Y_1(8)$, and stable under $\Gal(\Qbar/\Q)$. Let $Y_1^{\mathrm{ns}}(8)$ be the Zariski closure of $N$ in $\A^3$, equivalently the union of the irreducible components of $Y_1(8)$ that meet $N$; it is a variety defined over $\Q$. Let $Y_0^{\mathrm{ns}}(8)=\pi\bigl(Y_1^{\mathrm{ns}}(8)\bigr)\subseteq Y_0(8)$. By Lemma~\ref{lem:fibers}(b), a non-symmetric $8$-cycle $\calO$ of $H_{t_0}$ corresponds to a point $(t_0,\calO)$ of $\pi(N)\subseteq Y_0^{\mathrm{ns}}(8)$. The following lemma shows that $Y_0^{\mathrm{ns}}(8)$ is a curve dominating the $t$-line.

Let $C$ be a curve with a morphism to the $t$-line such that every irreducible component of $C$ dominates the $t$-line. Then, for all but finitely many $t_0\in\Qbar$, the fiber of $C$ over $t_0$ consists of the same number of $\Qbar$-points, namely the sum of the degrees $[\Qbar(C_i):\Qbar(t)]$ over the components $C_i$ of $C$; we call this number the \emph{degree} of $C$ over the $t$-line.

\begin{lemma}\label{lem:count8}
\leavevmode
\begin{enumerate}[\upshape(a)]
\item For all but finitely many $t_0\in\Qbar$, the map $H_{t_0}$ has exactly $30$ cycles of length $8$: $6$ of type~I, $12$ of type~II, and $12$ non-symmetric.
\item The varieties $Y_1^{\mathrm{ns}}(8)$ and $Y_0^{\mathrm{ns}}(8)$ are curves, every irreducible component of which dominates the $t$-line. Moreover, $Y_0^{\mathrm{ns}}(8)$ has degree $12$ over the $t$-line.
\end{enumerate}
\end{lemma}

\begin{proof}
(a) For $m=2,4$, let $R_{2m}(t,z)$ be the resultant with respect to $y$ of $x_m-x_{-m}$ and $x_{m+1}-x_{1-m}$ after the substitution $x=z-2y$. Since $H^{2m}(P)=P$ if and only if $H^m(P)=H^{-m}(P)$, the common zeros of these two polynomials are the points of $\Per(2m)$, written in the coordinates $(t,z,y)$. The second polynomial is monic in $y$, of degree $2^m$, so for every $t_0$ the roots of $R_{2m}(t_0,z)$ are the values of $x+2y$ at the fixed points of $H_{t_0}^{2m}$. 

The polynomials $R_8$ and $R_4$ have degrees $256$ and $16$ in $z$, with leading coefficient $1$. A computation shows that $R_8(2,z)$ and $R_4(2,z)$ are squarefree, so the discriminants of $R_8$ and $R_4$ with respect to $z$ are polynomials in $t$ that do not vanish at $t=2$, and therefore vanish at only finitely many $t_0$; for all other $t_0$ the polynomials $R_8(t_0,z)$ and $R_4(t_0,z)$ have exactly $256$ and $16$ distinct roots. Since $H_{t_0}^n$ has at most $2^n$ fixed points for every $n\ge 1$ \cite{FriedlandMilnor}*{Theorem~3.1}, it follows that for all but finitely many $t_0$, $H_{t_0}^8$ and $H_{t_0}^4$ have exactly $256$ and $16$ distinct fixed points. Hence $H_{t_0}$ has $240$ points of exact period $8$, forming $30$ cycles.

By Lemmas~\ref{lem:symper} and~\ref{lem:Dstar}(a), the points of $\Delta$ of exact period $8$ correspond to the roots $a$ of $F_{\mathrm I}(t_0,a)$ with $h_{\mathrm I}(t_0,a)\neq0$. Since $F_{\mathrm I}$ is monic of degree $12$ in $a$, squarefree, and coprime to $h_{\mathrm I}$, for all but finitely many $t_0$ there are
exactly $12$ such roots. Each type~I cycle contains exactly two of the corresponding points (Lemma~\ref{lem:symmetric}(b)), so there are $6$ type~I cycles. In the same way, using that $F_{\mathrm{II}}$ is monic of degree $24$ in $a$, squarefree, and coprime to $h_{\mathrm{II}}$, there are $12$ type~II cycles, and the remaining $12$ cycles are non-symmetric.

(b) By~(a), $N$ is nonempty, so $Y_1^{\mathrm{ns}}(8)$ is a nonempty union of irreducible components of $Y_1(8)$; by Lemma~\ref{lem:curves}, each of these is a curve dominating the $t$-line. Since $\pi$ is finite, it maps each component of $Y_1^{\mathrm{ns}}(8)$ onto an irreducible closed curve in $Y_0(8)$, and this curve
dominates the $t$-line because $\pi$ is compatible with the projections to the $t$-line. The irreducible components of $Y_0^{\mathrm{ns}}(8)=\pi\bigl(Y_1^{\mathrm{ns}}(8)\bigr)$ are exactly these image curves; hence every component is a curve dominating the $t$-line, and the degree of $Y_0^{\mathrm{ns}}(8)$ over the $t$-line
is defined. 

Every irreducible component of $Y_1^{\mathrm{ns}}(8)$ meets the open set $N$, so the complement of $N$ meets each component in a proper closed subset, hence in finitely many points. Thus $Y_1^{\mathrm{ns}}(8)\setminus N$ is finite, so for all but finitely many $t_0$ the fiber of $Y_1^{\mathrm{ns}}(8)$ over $t_0$ is contained in $N$, and therefore consists of the points $(t_0,P)$ with $P$ on a non-symmetric $8$-cycle of $H_{t_0}$. By Lemma~\ref{lem:fibers}(b), the fiber of $Y_0^{\mathrm{ns}}(8)$ over $t_0$ consists of the points $(t_0,\calO)$ with $\calO$ a non-symmetric $8$-cycle of $H_{t_0}$; by~(a), there are $12$ of these for all but
finitely many $t_0$. Hence $Y_0^{\mathrm{ns}}(8)$ has degree $12$.
\end{proof}

We now construct a birational model of the curve $Y_0^{\mathrm{ns}}(8)$ using two polynomials that are $H$-invariant on $\Per(8)$: the orbit sum $u$ and the polynomial $\theta$ defined by
\[
  \theta_1=\sum_{i=0}^{7}x_ix_{i+1}x_{i+3},\qquad
  \theta_2=\sum_{i=0}^{7}x_ix_{i+2}x_{i+3},\qquad
  \theta=\theta_1-\theta_2\in\Q[t,x,y].
\]

\begin{lemma}\label{lem:theta}
\leavevmode
\begin{enumerate}[\upshape(a)]
\item On $\Per(8)$ we have $\theta\circ H=\theta$; hence $\theta$ is constant on $8$-cycles of $H$.
\item On $\Per(8)$ we have $\theta\circ\sigma=-\theta$; hence $\theta$ vanishes on symmetric $8$-cycles.
\item The function $\theta$ vanishes identically on $\Per(4)$.
\end{enumerate}
\end{lemma}

\begin{proof}
On $\Per(8)$ we have $x_{i+8}=x_i$, so in $\theta_1$ and $\theta_2$ the indices may be read modulo $8$, and any bijection of $\Z/8\Z$ applied to the summation index permutes the terms.

(a) Since $x_i\circ H=x_{i+1}$, the polynomials $\theta_1\circ H$ and $\theta_2\circ H$ are obtained from $\theta_1$ and $\theta_2$ by the shift $i\mapsto i+1$, so $\theta_j\circ H=\theta_j$ on $\Per(8)$ for $j=1,2$.

(b) By the proof of Lemma~\ref{lem:orbitsum}, $x_i\circ\sigma=x_{1-i}$ on $\Per(8)$. Hence $\theta_1\circ\sigma=\sum_i x_{1-i}x_{-i}x_{-2-i}$; substituting $i\mapsto -2-i$ gives $\sum_i x_{i+3}x_{i+2}x_i=\theta_2$. Similarly $\theta_2\circ\sigma=\theta_1$, so $\theta\circ\sigma=-\theta$. If $\calO$ is symmetric, then $\theta(\calO)=\theta(\sigma\calO)=-\theta(\calO)$, so $\theta(\calO)=0$.

(c) On $\Per(4)$ we have $x_{i+4}=x_i$. Replacing $i$ by $i+1$ in $\theta_2$ gives
\[\theta_2=\sum_{i=0}^{7}x_{i+1}x_{i+3}x_{i+4}=\sum_{i=0}^{7}x_{i+1}x_{i+3}x_i=\theta_1.\qedhere\]
\end{proof}

\begin{proposition}\label{prop:Z}
Let $\Theta=(t,u,\theta)\colon\Per(8)\to\A^3$, where $u$ is the orbit sum for $n=8$, and let $(t,U,V)$ be the coordinates on the target $\A^3$. Let $Z$ be the Zariski closure of $\Theta\bigl(Y_1^{\mathrm{ns}}(8)\bigr)$. Since $u$ and $\theta$ are $H$-invariant on $\Per(8)$, the restriction of $\Theta$ to $Y_1(8)$ descends to a morphism $Y_0(8)\to\A^3$. Its restriction to $Y_0^{\mathrm{ns}}(8)$ is a morphism $\kappa\colon Y_0^{\mathrm{ns}}(8)\to Z$. Then:
\begin{enumerate}[\upshape(a)]
\item $Z$ is the union of the irreducible components of $\overline{\Theta(\Per(8))}$ that are not contained in the plane $V=0$;
\item $\kappa$ is birational;
\item $Z$ is birational over $\Q$ to the hyperelliptic curve $W\colon y^2=f(m)$, where
\begin{multline*}
  f(m) = -m^{17} - 24m^{16} - 56m^{15} + 104m^{14} + 420m^{13} + 76m^{12} - 880m^{11} - 772m^{10} \\
  + 154m^9 + 384m^8 + 712m^7 + 896m^6 - 124m^5 + 332m^4 - 224m^3 + 28m^2 - m .
\end{multline*}
\item The set of rational points on $W$ is $W(\Q) = \{\infty,\ (0,0),\ (1,\pm 32),\ (-1,\pm 32)\}$.
\end{enumerate}
\end{proposition}

\begin{proof}
(a) Let $Z'$ be the union of the components described in~(a); we show that $Z=Z'$. Since $N$ is dense in $Y_1^{\mathrm{ns}}(8)$, $Z$ is the closure of $\Theta(N)$. Hence
\[
  \overline{\Theta(\Per(8))}=Z\cup\overline{\Theta(\Per(8)\setminus N)}.
\]
A point of $\Per(8)\setminus N$ either lies in $\Per(4)$ or has exact period $8$ and lies on a symmetric cycle; thus $\theta$ vanishes on $\Per(8)\setminus N$ by Lemma~\ref{lem:theta}(b),(c). It follows that the second set displayed above is contained in the plane $V=0$. Each component of $Z'$ is irreducible and contained in this union, but not in the plane $V=0$, so it is contained in $Z$. Thus $Z'\subseteq Z$.

We obtain equations for $Z'$ by elimination and saturation. Let $I=(x_8-x,\,x_9-y)$, extended to $\Q[t,x,y,U,V]$. The zero set of $I+(U-u,\,V-\theta)$ in $\A^5$ consists of the points $\bigl(t,x,y,u(t,x,y),\theta(t,x,y)\bigr)$ with $(t,x,y)\in\Per(8)$, and its projection to the coordinates $(t,U,V)$ is $\Theta(\Per(8))$. Hence, by
\cite{CLO}*{Chapter~4, \S4, Theorem~4}, the closure $\overline{\Theta(\Per(8))}$ is the zero set of the elimination ideal
\[
  J = \bigl(I+(U-u,\,V-\theta)\bigr)\cap\Q[t,U,V].
\]
By \cite{CLO}*{Chapter~4, \S4, Theorem~10(iii)}, the saturation of $J$ with respect to the ideal $(V)$ defines the Zariski closure of $\overline{\Theta(\Per(8))}\setminus\{V=0\}$, which is the union of the irreducible
components of $\overline{\Theta(\Per(8))}$ not contained in the plane $V=0$, that is, $Z'$.

A computation shows that $Z'$  has degree $12$ over the $t$-line. Every component of $Z$ is the closure of $\Theta(Y)$ for some component $Y$ of $Y_1^{\mathrm{ns}}(8)$. By Lemma~\ref{lem:count8}, $Y$ is a curve dominating the $t$-line; since $\Theta$ preserves the coordinate $t$, the same is true of $\overline{\Theta(Y)}$. Thus the degree of $Z$ over the $t$-line is defined. Since $Z$ is the closure of the image of $\kappa$, the morphism $\kappa$ is dominant. Its image thus contains all but finitely many points of $Z$, and since $Y_0^{\mathrm{ns}}(8)$ has degree $12$ by Lemma~\ref{lem:count8}, $Z$ has degree at most $12$. If $Z$ had a component $X$ not contained in $Z'$, then $X\cap Z'$ would be finite, so for all but finitely many $t_0$ the fiber of $Z$ over $t_0$ would contain the $12$ points of the fiber of $Z'$ and at least one further point on $X$. This contradicts the fact that $Z$ has degree at most $12$. Therefore $Z=Z'$.

(b) By~(a) and Lemma~\ref{lem:count8}(b), both $Y_0^{\mathrm{ns}}(8)$ and $Z$ have degree $12$ over the $t$-line. Moreover, $\kappa$ is compatible with the projections to the $t$-line, and its image contains all but finitely many points of $Z$. Hence for all but finitely many $t_0\in\Qbar$, $\kappa$ maps the $12$ points of the fiber of $Y_0^{\mathrm{ns}}(8)$ over $t_0$ onto the $12$ points of the fiber of $Z$, and therefore injectively. Thus $\kappa$ is dominant and injective on $\Qbar$-points outside a finite set. Since the base field has characteristic $0$, it follows that $\kappa$ is birational.

(c) \textsc{Magma}'s \texttt{IsHyperelliptic}, applied to the equations for $Z$, gives a birational map $\psi\colon Z\dashrightarrow W$.

(d) A $2$-descent shows that the Jacobian of $W$ has rank at most $2$, less than the genus $8$, and the classes $[(1,32)-\infty]$ and $[(-1,32)-\infty]$ generate a subgroup of rank $2$. The Chabauty--Coleman method at $p=3$, using the implementation of \cite{BalakrishnanTuitman}, then gives the six points listed in~(d).
\end{proof}

\begin{proposition}\label{prop:nonsym}
There is no $t_0 \in \Q$ such that $H_{t_0}$ has a Galois-invariant non-symmetric $8$-cycle.
\end{proposition}

\begin{proof}
Suppose $t_0\in\Q$ and $H_{t_0}$ has such a cycle $\calO$. Then $(t_0,\calO)$ is a rational point of $Y_0^{\mathrm{ns}}(8)$ by Lemma~\ref{lem:fibers}(c), and $\kappa(t_0,\calO)=\bigl(t_0,u(\calO),\theta(\calO)\bigr)\in Z(\Q)$. Computing the rational points of $Z$ in the base locus of the known birational map $\psi:Z\dashrightarrow W$, and in the fiber of $\psi$ over each point of $W(\Q)$, we obtain none. Hence $Z(\Q)=\emptyset$, yielding a contradiction.
\end{proof}

\subsection{Proof of Theorem~\ref{thm:B}}
By the classification in \S\ref{subsec:8plus}, a rational $8$-cycle is of type~I, of type~II, or non-symmetric. These cases are excluded by Propositions~\ref{prop:typeI}, \ref{prop:typeII}, and \ref{prop:nonsym}, respectively.\qed

% --- Galois-invariant 8-cycles ---

\subsection{Galois-invariant \texorpdfstring{$8$}{8}-cycles}\label{subsec:galois8}
Theorem~\ref{thm:B} does not extend to Galois-invariant cycles; in fact, there are infinitely many $t_0\in\Q$ for which $H_{t_0}$ has a Galois-invariant $8$-cycle of type~I. The idea is as follows. A computation shows that the quotient of $D_{\mathrm I}$ by the involution $\tau_{\mathrm I}$ of Lemma~\ref{lem:Dstar}(c) is birational to $\mathbb{P}^1$ over $\Q$, so it has infinitely many rational points. Since $D_{\mathrm I}(\Q)=\emptyset$, each such point pulls back to a pair of conjugate quadratic points $(t_0,a)$ and $(t_0,a')$ of $D_{\mathrm I}$ with $t_0\in\Q$. By Lemma~\ref{lem:Dstar} and its proof, with finitely many exceptions the point $(a,a)$ has exact period $8$ under $H_{t_0}$, and $H_{t_0}^4(a,a)=(a',a')$. Hence the conjugate points $(a,a)$ and $(a',a')$ lie on the same $8$-cycle, which is therefore Galois-invariant.

For example, let $t_0=-\tfrac{67}{48}$ and $s=\sqrt{-15}$. A direct computation using~\eqref{eq:recurrence} shows that $H_{t_0}$ has the $8$-cycle with points $(a_i,a_{i+1})$, where
\[
  a_0=a_1=\tfrac{-6+s}{12},\qquad a_2=\tfrac{-9-2s}{12},\qquad
  a_3=\tfrac{-9+2s}{12},
\]
and $a_{i+4}$ is the conjugate of $a_i$ over $\Q$, with indices modulo $8$. Conjugation acts on the cycle as $H_{t_0}^4$, so the cycle is Galois-invariant.

\end{document}